\documentclass[12pt]{article}
\usepackage[margin=1in]{geometry}
\usepackage{amsmath,amssymb,amsthm,mathtools,tikz}
\usetikzlibrary{arrows.meta,calc}
\usepackage{enumitem}
\usepackage{tabularx}
\newcommand{\Ball}{\overline B^{m}}
\newcommand{\conv}{\operatorname{conv}}
\definecolor{ink}{HTML}{234367}
\definecolor{lift}{HTML}{812E96}
\definecolor{ball}{HTML}{BC5916}
\usepackage{array,booktabs,longtable}
\usepackage{microtype}
\usepackage{hyperref}
\hypersetup{colorlinks=true,linkcolor=blue,citecolor=blue,urlcolor=blue}
\allowdisplaybreaks

\newtheorem{theorem}{Theorem}[section]
\newtheorem{lemma}[theorem]{Lemma}
\newtheorem{proposition}[theorem]{Proposition}

\theoremstyle{definition}
\newtheorem{definition}[theorem]{Definition}
\theoremstyle{remark}
\newtheorem{remark}[theorem]{Remark}

\newcommand{\E}{\mathbb E}
\newcommand{\Pp}{\mathbb P}
\newcommand{\R}{\mathbb R}

\newcommand{\op}{\mathrm{op}}
\newcommand{\HS}{\mathrm{HS}}

\newcommand{\sgn}{\operatorname{sgn}}
\newcommand{\Unif}{\operatorname{Unif}}
\newcommand{\diag}{\operatorname{diag}}

\title{Slicing Boolean Edges by Random Hyperplanes and Random Degree-Two Hypersurfaces}
\author{Chun-Kai Tseng, Alexander Volberg}
\date{December 2026}

\begin{document}
\maketitle

\begin{abstract}
We study the slicing of Boolean edges by random quadratic hypersurfaces
and hyperplanes. In the quadratic model, the hypersurfaces are given by
$x^\top A_jx+\langle b_j,x\rangle=t_j$, where the $A_j$ are independent
zero-diagonal Gaussian Wigner matrices and the $b_j$ are independent
$N(0,n^{-1}I_n)$ vectors, independent of the matrices. In the linear model,
the hyperplanes are given by $\langle b_j,x\rangle=t_j$, where the
normals are drawn independently from $N(0,n^{-1}I_n)$ or uniformly from
the unit sphere. In each model, for $m\le c_0 n/\log n$, with probability
at least $1-e^{-c_1 n}$ over the random coefficients, every choice of
thresholds $(t_j)_{j=1}^m$ leaves some edge unsliced.

Starting from a fixed interior point $U$, we construct a common bias
$P=U+\theta V$ for which all $m$ quadratic polynomials differ from their
thresholds by at least a constant times $\sqrt{n/m}$. To do this, we first
prove a covering estimate for the linear part of the increment. A continuous
right inverse and a perturbation lemma of Rudin then give a covering
estimate for the full increment. The Hanson--Wright inequality controls
the probability of sampling a sliced edge, as at least one endpoint must
exhibit a large deviation. In the Gaussian linear model, the covering
estimate gives the bias directly. The result for uniform directions follows
by normalizing each Gaussian vector and rescaling its threshold by the
same factor.
\end{abstract}

\tableofcontents

\section{Introduction}
For $j\in[m]$, let
\[
q_j(x)=x^\top A_jx+\langle b_j,x\rangle-t_j,
\]
where $A_j$ is a random symmetric matrix, $b_j$ is a random vector, and $t_j\in\R$ is an arbitrary number, which we call a threshold. We say that $\{q_j=0\}$ slices the Boolean edge
$\{x,x^{\oplus k}\}$ if $q_j(x)q_j(x^{\oplus k})<0$, where
$x^{\oplus k}$ is obtained by flipping the $k$th coordinate of
$x\in\{-1,1\}^n$. We use the strict sign convention throughout.

\subsection{History}
How many hyperplanes are needed to slice every edge of the $n$-dimensional
Boolean cube? This question goes back to the 1970s. O'Neil's bound
\cite{ONeil} on the number of edges sliced by a single hyperplane gives
a lower bound of order $\sqrt n$. Nearly fifty years later, Yehuda and
Yehudayoff \cite{YY} improved this to $\Omega(n^{0.51})$. Klein
\cite{klein2022slicing} proved a lower bound of
$\Omega(n^{2/3}/(\log n)^{4/3})$, and Sauermann and Xu \cite{SX} improved
it to $\Omega(n^{13/19}/(\log n)^{32/19})$. More recently, Xie \cite{Xie}
proved a lower bound of $n^{1-C/\sqrt{\log n}}$ for an absolute constant
$C>0$. In fact, below this bound there is a vertex at which $n-o(n)$
incident edges are unsliced. Wang and Zhang \cite{WZ} improved the lower
bound for the number of hyperplanes to $\Omega(n/\log n)$.
Their result also implies the conclusions of Theorems~\ref{thm:linear Gaussian}
and~\ref{thm:linear uniform sphere}, for which we give a direct probabilistic
proof in Section~7.

What happens if we replace hyperplanes by quadratic hypersurfaces?
Bounds on the average sensitivity of polynomial threshold functions
\cite{Kane,OpenAI} give a starting point. Indeed, the bound
$O(\sqrt n)$ for degree two \cite[Theorem~1]{OpenAI} implies that a
single quadratic hypersurface slices at most an $O(1/\sqrt n)$ fraction
of the edges, since each strictly sliced edge contributes to the sensitivity
at both endpoints. Counting edges thus gives a lower bound of order
$\sqrt n$.

\subsection{Our result and structure}
To the best of our knowledge, no previous work has obtained
a lower bound of order $n/\log n$ for the random quadratic model of
Section~\ref{sec:model} with thresholds chosen after observing all the
coefficients. This is the content of Theorem~\ref{thm:main}.

Our proof is inspired by Klein's random-bias construction for hyperplanes
\cite{klein2022slicing}. Klein uses a decomposition to handle different
configurations of the normal vectors. For quadratic hypersurfaces, even
the gradient directions depend on the choice of the base point. In the
random model we can fix this point in advance and use concentration to
control the resulting directions. The proof has four steps.
\begin{enumerate}[label=\textbf{Step \arabic*.},leftmargin=4.2em]
\item Fix an interior point $U=a\varepsilon$ and form the half-gradients
$g_j=A_jU + b_j/2$.
\item Put $G=[g_1\ \cdots\ g_m]$. Prove that, with high probability,
$G^\top[-1,1]^n$ contains a large Euclidean ball and the quadratic
remainders admit a uniform bound in $\ell_2^m$.
\item Given the thresholds $(t_j)_{j=1}^m$, choose $V\in[-1,1]^n$ so that the increment
from $U$ to $P=U+\theta V$ moves every $q_j$ far away from zero. This is
the main step of the proof.
\item Sample a vertex $X$ with independent coordinates of mean $P_i$. A sign change on an edge forces a large deviation from $M_j(P)$, which is introduced in \eqref{mean} below, at one
endpoint. Apply the Hanson--Wright inequality \cite{RudelsonVershynin2013}
and take a union bound over $j$.
\end{enumerate}

\begin{theorem}[Random degree-two model]\label{thm:main}
There are absolute constants $c_0,c_1>0$ and $n_0\ge4$ such that the
following holds. Let $n\ge n_0$ and 
$$
1\le m\le c_0 \frac{n}{\log n}.
$$
Draw $(A_j,b_j)_{j=1}^m$ as in Section~\ref{sec:model}. With probability at least
$1-e^{-c_1n}$ over the matrices and vectors, for every choice of thresholds $(t_1,\dots,t_m)\in\R^m$,
there is a Boolean edge not sliced by any of the $m$ hypersurfaces.
\end{theorem}
%The edge may depend on the matrices, the vectors and the thresholds.

Using the same argument (but without the quadratic terms), we are able to derive the same result for random linear model:
\begin{theorem}[Random linear model with Gaussian vectors]\label{thm:linear Gaussian}
There are absolute constants $c_0,c_1>0$ and $n_0\ge4$ such that the
following holds. Let $n\ge n_0$ and 
$$
1\le m\le c_0 \frac{n}{\log n}.
$$
Draw $(b_j)_{j=1}^m$ independently with the distribution $N(0,n^{-1}I_n)$. With probability at least
$1-e^{-c_1n}$ over the vectors, for every choice of thresholds $(t_1,\dots,t_m)\in\R^m$,
there is a Boolean edge not sliced by any of the $m$ hyperplanes:
\[
\langle b_j, x \rangle = t_j, \ \text{ for } j \in [m].
\]
\end{theorem}

As a corollary, we are able to prove the same result with $(b_j)_j$ follows the uniform distribution on the sphere, which is probably the most natural randomization of the slicing problem by hyperplanes.

\begin{theorem}[Random linear model with uniform vectors on the unit sphere]\label{thm:linear uniform sphere}
There are absolute constants $c_0,c_1>0$ and $n_0\ge4$ such that the
following holds. Let $n\ge n_0$ and 
$$
1\le m\le c_0 \frac{n}{\log n}.
$$
Draw $(b_j)_{j=1}^m$ independently with uniform distribution on the unit sphere $\mathbb{S}^{n-1}$. With probability at least
$1-e^{-c_1n}$ over the vectors, for every choice of thresholds $(t_1,\dots,t_m)\in\R^m$,
there is a Boolean edge not sliced by any of the $m$ hyperplanes:
\[
\langle b_j, x \rangle = t_j, \ \text{ for } j \in [m].
\]
\end{theorem}

\section{Random coefficient model and construction}\label{sec:model}
The matrices $A_1,\dots,A_m$ are symmetric, with
\[
(A_j)_{ii}=0,\qquad (A_j)_{rs}\sim N(0,n^{-2})\quad(r<s).
\]
All entries above the diagonal are independent across pairs $(r,s)$
and across $j$. Let $b_1,\dots,b_m$ be independent random vectors with
\[
b_j\sim N(0,n^{-1}I_n),
\]
independent of all the matrices. Fix $\varepsilon\in\{-1,1\}^n$ before drawing the matrices and vectors.
Set
\[
a=1/8,\qquad U=a\varepsilon,\qquad \kappa=\sqrt{a^2+1/4},
\]
\[
g_j=A_jU+b_j/2=\tfrac12\nabla q_j(U),\qquad G=[g_1\ \cdots\ g_m].
\]
We retain $\kappa$ in the estimates to indicate how the base point affects
the covering radius. For $p\in[-1,1]^n$, let $\mu_p$ be the product
measure on $\{-1,1\}^n$ given by
\[
\mu_p(x)=\prod_{i=1}^n\frac{1+p_ix_i}{2}.
\]
Since $\E_{\mu_p}X_rX_s=p_rp_s$ for $r\ne s$ and $A_j$ has zero diagonal,
\begin{equation}\label{mean}
M_j(p):=\E_{\mu_p}q_j(X)=p^\top A_jp+\langle b_j,p\rangle-t_j = q_j(p).
\end{equation}
We will choose $V\in[-1,1]^n$ and $0<\theta\le 1/2-a$ so that
$P=U+\theta V$ satisfies $\|P\|_\infty\le1/2$ and all $|M_j(P)|$ are large.

\section{Notation and events used in the proof}\label{sec:notation}

\begin{center}
\renewcommand{\arraystretch}{1.19}
\begin{tabularx}{\linewidth}{@{}l>{\raggedright\arraybackslash}X@{}}
\toprule
Notation & Meaning\\\midrule
$n,m$ & Dimension of the cube and number of hypersurfaces.\\
$[-1,1]^n,\ \Ball(0,R)$ & The cube $[-1,1]^n$ and the closed Euclidean ball of radius $R$ in $\R^m$.\\
$A_j,b_j,t_j,q_j$ & Coefficient matrix, linear coefficient vector, threshold and polynomial $x^\top A_jx+\langle b_j,x\rangle-t_j$.\\
$a,\varepsilon$ & The constant $a=1/8$ and a fixed sign vector $\varepsilon\in\{-1,1\}^n$ in the quadratic model.\\
$U,g_j,G$ & Base point $a\varepsilon$, half-gradient $A_jU+b_j/2$ and matrix with columns $g_j$.\\
$\kappa$ & The constant $\sqrt{a^2+1/4}$ arising from the two terms in $g_j$.\\
$\Sigma$ & Common covariance matrix of the columns of $G$.\\
$\|\cdot\|_{\op},\|\cdot\|_{\HS}$ & Euclidean operator norm and Hilbert--Schmidt norm.\\
$S(V)$ & Vector $(V^\top A_jV)_{j=1}^m$ of quadratic remainders.\\
$\mathcal G$ & Event in Definition~\ref{def:good}, determined by the matrices and vectors for fixed $U$.\\
$R,\phi$ & Covering radius $c_L\kappa\sqrt n$ and continuous right inverse of $G^\top$ on the ball.\\
$V,\theta,P$ & Displacement in $[-1,1]^n$, step size and bias $U+\theta V$.\\
$\mu_P,M_j(P)$ & Product measure with mean $P$ and mean of $q_j$ under this measure.\\
$D$ & Common lower bound $d_0\sqrt{n/m}$ for $|M_j(P)|$.\\
$X,K,\xi$ & Vertex sampled from $\mu_P$, independent uniform coordinate in $[n]$ and centered vector $X-P$.\\
$\mathcal C_j$ & Event that $\{q_j=0\}$ slices $\{X,X^{\oplus K}\}$.\\
\midrule
\multicolumn{2}{@{}l}{\textit{Linear models (Section~7)}}\\
$B$ & The matrix $[b_1\ \cdots\ b_m]$ with independent $N(0,I_n/n)$ columns.\\
$U,\theta,P$ & The choices $U=0$, $\theta=1/2$ and $P=V/2$.\\
\bottomrule
\end{tabularx}
\end{center}

\section{The good event}
\subsection{Distribution of the gradient directions}\label{sec:gradientlaw}
Fix $j\in[m]$. Each coordinate
$(g_j)_i=\sum_{r\ne i}(A_j)_{ir}U_r+(b_j)_i/2$ is a linear combination of the
independent Gaussian entries above the diagonal and the coordinates of $b_j$. Thus $g_j$ is centered
Gaussian and $\E(g_j)_i^2=(n-1)a^2/n^2+1/(4n)$. For $i\ne k$, the only entry
shared by $(g_j)_i$ and $(g_j)_k$ is $(A_j)_{ik}$, so
$\E[(g_j)_i(g_j)_k]=U_iU_k/n^2$. Hence
\begin{equation}\label{eq:glaw}
g_j\sim N(0,\Sigma),\qquad
\Sigma=\frac{1}{4n}I_n+\frac{a^2}{n^2}\big((n-2)I_n+\varepsilon\varepsilon^\top\big).
\end{equation}
Here $\operatorname{Cov}(b_j/2)=I_n/(4n)$, and $b_j$ is independent of $A_jU$.
The eigenvalues on $\varepsilon^\perp$ and along $\varepsilon$ are
$a^2(n-2)/n^2+1/(4n)$ and $2a^2(n-1)/n^2+1/(4n)$, respectively. For $n\ge4$,
\begin{equation}\label{eq:covcompare}
\frac{\kappa^2}{2n}I_n\preceq\Sigma\preceq\frac{2\kappa^2}{n}I_n.
\end{equation}
The constants are uniform in the fixed choice of $\varepsilon$. We only
need the estimates for one such choice.

Since the columns are independent, $G\overset d=\Sigma^{1/2}Z$ for an
$n\times m$ standard Gaussian matrix $Z$. For $m\le n$, applying
\eqref{eq:gaussop} with $t=\sqrt n$ gives
\begin{equation}\label{eq:Gop}
\begin{aligned}
\Pp_{A,b}(\|G\|_{\op}>5\kappa)&\le \Pp_Z(\|\Sigma\|_{\op}^{1/2} \cdot\|Z\|_{\op} >5\kappa) 
\le \Pp_Z \left( \sqrt{\frac{2\kappa^2}{n}} \cdot \|Z\|_\op > 5\kappa \right)\\
&\le \Pp_Z (\|Z\|_\op > 3\sqrt{n}) \le e^{-n/2}.
\end{aligned}
\end{equation}

\subsection{Definition of the good event and the exceptional probability control}
We need two uniform estimates. The first controls the linear part from
below in every direction. The second controls all the quadratic terms
together. Write $S(V)=(V^\top A_jV)_{j=1}^m \in \mathbb{R}^m$.

\begin{definition}\label{def:good}
For absolute constants $c_L\in(0,1)$ and $C_1\ge1$, let $\mathcal G$ be
the event that
\begin{align}
\|G\|_{\op}&\le5\kappa, &
\inf_{\|w\|_2=1}\|Gw\|_1&\ge c_L\kappa\sqrt n,\label{linear}\\
\sup_{V\in [-1,1]^n}\|S(V)\|_2&\le C_1\sqrt n, &
\max_{j\in[m]}\|A_j\|_{\op}&\le C_1/\sqrt n,\label{quadratic}\\
\max_{j\in[m]}\|A_j\|_{\HS}&\le 2, & \max_{j\in[m]}\|b_j\|_2&\le 2.\label{hs}
\end{align}
\end{definition}

\begin{proposition}\label{prop:good}
There are absolute choices of $c_L,C_1,\delta,c_1>0$ such that for
$1\le m\le\delta n$ and all sufficiently large $n$,
$\Pp_{A,b}(\mathcal G^c)\le e^{-c_1n}$.
\end{proposition}
\begin{proof}
For $0<\eta<1$, take an $\eta$-net $\mathcal N_\eta$ of the Euclidean unit
sphere in $\R^m$ with at most $(1+2/\eta)^m$ points. Indeed, the balls
of radius $\eta/2$ around a maximal $\eta$-separated set have disjoint
interiors and lie in the ball of radius $1+\eta/2$.

\smallskip\noindent\emph{The linear inequalities    \eqref{linear}.}
For fixed $\|w\|_2=1$, independence of the columns gives
$Gw\sim N(0,\Sigma)$. The coordinates can be correlated, but each has
variance $(n-1)a^2/n^2+1/(4n)$. Therefore
\[
\E\|Gw\|_1=\sqrt{\frac{2}{\pi}}\sqrt{(n-1)a^2+n/4}\ge \kappa\sqrt n/2.
\]
By \eqref{eq:covcompare}, the function $z\mapsto\|\Sigma^{1/2}z\|_1$
has Euclidean Lipschitz constant at most
$\sqrt n\|\Sigma^{1/2}\|_{\op}\le\sqrt2\kappa$. Gaussian concentration
\cite{BLM} gives
\[
\Pp_{A,b}\big(\|Gw\|_1<\kappa\sqrt n/4\big)\le e^{-n/64}.
\]
Take $\eta=1/40$. Except on a set of probability at most
$81^m e^{-n/64}+e^{-n/2}$, $\|Gu\|_1\ge \kappa\sqrt n/4$ at every net point $u$
and $\|G\|_{\op}\le5\kappa$ by \eqref{eq:Gop}. For any unit $w$, choose
$u\in\mathcal N_\eta$ with $\|w-u\|_2\le\eta$. Then
\[
\|Gw\|_1\ge\|Gu\|_1-\sqrt n\|G\|_{\op}\eta
\ge \kappa\sqrt n/8.
\]
Thus we may take $c_L=1/8$.\medskip

\smallskip\noindent\emph{The quadratic inequalities \eqref{quadratic}.}
For $w\in\R^m$ put $A(w)=\sum_j w_j A_j$. For each fixed unit $w$,
$A(w)$ has the same law as $A_1$, since the entries above the diagonal
are independent centered Gaussians of variance $n^{-2}\sum_j w_j^2$.
By \eqref{eq:Wignerop}, except on a set of probability at most
$5^m e^{-n/2}$, we have $\|A(u)\|_{\op}\le9/\sqrt n$ for every
$u\in\mathcal N_{1/2}$. Put
\[
T=\sup_{\|w\|_2=1}\|A(w)\|_{\op}.
\]
Now, for every $\varepsilon>0$, we find a unit vector $w$ with $\|A(w)\|_{\op} \ge T-\varepsilon$. Take $u \in \mathcal{N}_{1/2}$ such that $\|w-u\|_2 \le 1/2$. Then,
\[
\begin{aligned}
T-\varepsilon &\le \|A(w)\|_{\op} \le \|A(u)\|_\op + \|A(u-w)\|_\op\\ 
&\le \frac{9}{\sqrt{n}} + \frac{T}{2},
\end{aligned}
\]
since $\|w-u\|_2 \le 1/2$. Therefore, we have $T-2\varepsilon \le \frac{18}{\sqrt{n}}$. Letting $\varepsilon \to 0$, we obtain $T \le 18/\sqrt{n}$. By taking $w=e_j$, we prove the latter part. For the former part, for every $V \in [-1,1]^n$,
\[
\begin{aligned}
\| S(V) \|_2 &= \| (V^\top A_j V)_j \|_2
= \sup_{\|w\|_2 = 1} \left| \sum_{j=1}^m w_j \cdot (V^\top A_j V) \right|\\
&= \sup_{\|w\|_2 = 1} \left| V^\top A(w)V \right| \le T\|V\|_2^2
\le \frac{18}{\sqrt{n}}\cdot n=18\sqrt n.
\end{aligned}
\]

This proves \eqref{quadratic} with $C_1=18$, even when $V$ is chosen
after observing all the matrices and vectors.\medskip

Finally, we prove the norm inequalities \eqref{hs}. Note that $n^2\|A_j\|_{\HS}^2/2$ follows the chi-square distribution with
$d=n(n-1)/2$ degrees of freedom. The upper bound in Appendix~\ref{app:chi}
with $x=d/4$ gives failure probability at most $me^{-d/4}$ for
the Hilbert--Schmidt norm bound. Similarly, $n\|b_j\|_2^2$ has the chi-square
distribution with $n$ degrees of freedom. Taking $x=n/4$ in the same
bound and taking a union bound over $j$, we obtain
\[
\Pp_b\left(\max_{j\in[m]}\|b_j\|_2>2\right)\le me^{-n/4}.
\]

Choose $\delta\le1$ so that
$\delta\log81\le1/128$ and $\delta\log5\le1/4$. The sum of the failure
probabilities is at most 
$$
\begin{aligned}
&\ \ \ \ 81^m e^{-n/64}+e^{-n/2} + 5^m e^{-n/2} + me^{-d/4}+me^{-n/4}\\
&\le \exp(\delta n \log81 - n/64) + \exp(-n/2) + \exp(\delta n \log 5-n/2) \\ &\quad{}+ \exp(-n(n-1)/8+\log m)+\exp(-n/4+\log m)\\
&\le \exp(-n/128) + \exp(-n/2) + \exp(-n/4) + \exp(-n)+\exp(-n/8)\\
&\le \exp(-c_1 n),
\end{aligned}
$$
for some absolute $c_1>0$ and all
sufficiently large $n$.
\end{proof}

\section{Making \texorpdfstring{$|M_j(P)|$}{the absolute means} large by choosing \texorpdfstring{$V$}{V}}
Fix the matrices and vectors on $\mathcal G$ and then take arbitrary thresholds
$t_1,\dots,t_m$. For $P=U+\theta V$, we have
\begin{equation}\label{increment}
\begin{aligned}
M_j(P)-M_j(U)&=2\theta U^\top A_jV+\theta\langle b_j,V\rangle+\theta^2 V^\top A_jV\\
&=2\theta\langle g_j,V\rangle+\theta^2 V^\top A_jV.
\end{aligned}
\end{equation}
We want each increment to have large absolute value and the same sign
as $M_j(U)$, with the convention $\sgn(0)=1$. We first determine
how large a ball the linear part covers. We then show that adding the
quadratic term preserves a fixed fraction of this radius.

\subsection{The linear covering}
\begin{lemma}\label{dual}
For $R>0$, $G^\top [-1,1]^n \supseteq\Ball(0,R)$ if and only if
$\|Gw\|_1\ge R$ for every $w\in\R^m$ with $\|w\|_2=1$.
\end{lemma}
\begin{proof}
Assume the former holds. For each $w\in\R^m$ with $\|w\|_2=1$,
\[
\begin{aligned}
\|Gw\|_1 &= \sup_{V\in [-1,1]^n} \langle V, Gw\rangle
= \sup_{V\in [-1,1]^n} \langle G^\top V,w \rangle
\\ &\ge \sup_{y\in\Ball(0,R)}\langle y,w\rangle=R \|w\|_2 = R.
\end{aligned}
\]
Conversely, assume the former does not hold. Then there exists a point $y_0$ in the ball that lies outside the compact convex set
$G^\top [-1,1]^n$. By the geometric version of the Hahn--Banach theorem, there exists a strictly separating hyperplane $\langle y,w \rangle = t$ where $\|w\|_2 =1$, $t<R$ such that
\[
\langle y_0,w \rangle > t, \qquad \langle G^\top V, w \rangle < t \ \text{ for every } V \in [-1,1]^n.
\]
Then $\|w\|_2=1$ and
\[
\begin{aligned}
\|Gw\|_1 &= \sup_{V\in [-1,1]^n} \langle V, Gw\rangle
= \sup_{V\in [-1,1]^n} \langle G^\top V,w \rangle
< t \le R.
\end{aligned}
\]
\end{proof}

By \eqref{linear}, we may therefore take
\begin{equation}\label{radius}
R=c_L\kappa\sqrt n,\qquad G^\top [-1,1]^n \supseteq\Ball(0,R).
\end{equation}

\begin{remark}
Intuitively, in order to make $|M_j(P)|$ large for each $j \in [m]$, one may first ask for the largest $r$ with
$[-r,r]^m\subseteq G^\top [-1,1]^n$ and try to control the quadratic perturbation componentwise. An almost identical proof of the duality lemma gives
$r=\inf_{\|w\|_1=1}\|Gw\|_1$. On $\mathcal G$,
\[
c_L\kappa\sqrt{n/m}\le r\le5\kappa\sqrt{n/m}.
\]
The lower bound follows from $\|w\|_2\ge\|w\|_1/\sqrt m$. For the upper
bound take $w=(1,\dots,1)/m$ and use
$\|Gw\|_1\le\sqrt n\|G\|_{\op}\|w\|_2$. It turns out that this componentwise estimate is insufficient for large $m$ since a coordinatewise bound for the quadratic perturbation is of order $\theta^2\sqrt n$, which can exceed $2\theta r$. 

Therefore, we turn to the Euclidean norm. The error bound
$\theta^2 C_1\sqrt n$ and the linear covering radius $2\theta R$ have
the same order in $n$. We can therefore choose $\theta$ independently
of $m$ before prescribing the individual coordinates.
\end{remark}

\subsection{A continuous right inverse}
We use the following perturbation lemma, which we found in Rudin's \emph{Real and Complex Analysis} \cite[Lemma~7.23]{Rudin}, in its rescaled form.

\begin{lemma}\label{rudin}
Let $F:\Ball(0,R)\to\R^m$ be continuous. If $0<\eta<1$ and
$\|F(y)-y\|_2<\eta R$ whenever $\|y\|_2=R$, then
$F(B^m(0,R))\supseteq B^m(0,(1-\eta)R)$, where $B^m$ denotes an open ball.
\end{lemma}

\begin{remark}
The lemma says that if $F$ is close to the identity on the boundary of
the ball, then its image contains the smaller ball $B^m(0,(1-\eta)R)$.
Rudin's proof uses the Brouwer fixed-point theorem in the following form.
Every continuous map from a closed Euclidean ball into itself has a fixed
point. See Brouwer's original proof \cite[Satz~4, p.~115]{Brouwer},
where the $m$-dimensional element is homeomorphic to a closed $m$-ball,
or the elementary proof in Hurewicz and Wallman
\cite[pp.~38--40]{HW}.
\end{remark}

In spirit, this lemma is what we need: the linear term covers a large Euclidean ball, and the quadratic perturbation, which is dominated, will preserve the large ball coverage only up to a small constant loss. However, to make the idea mathematically rigorous, we need more work and caution. 

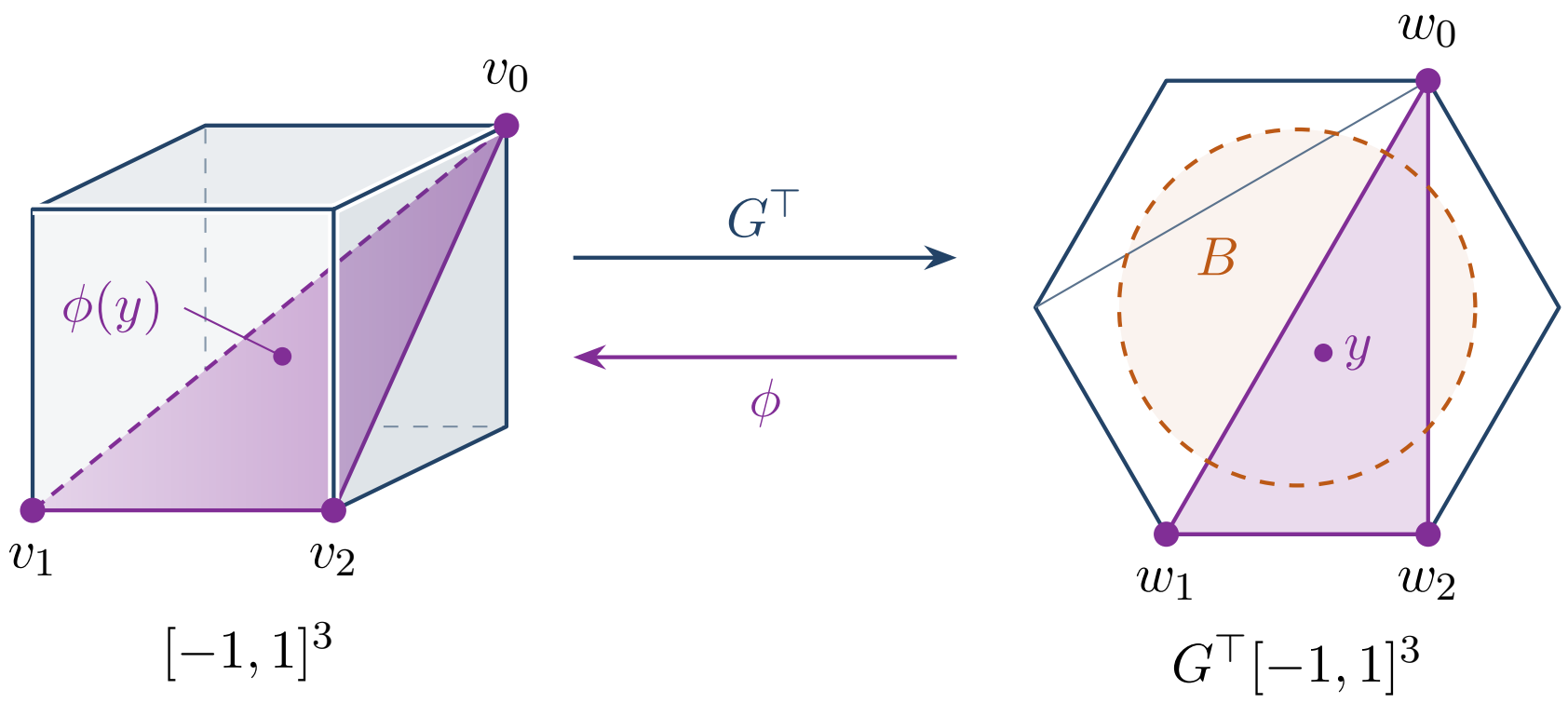
\begin{figure}[htbp]
\centering
\begin{tikzpicture}[scale=.93,>=Stealth, line join=round,
  every node/.style={font=\small},dot/.style={circle,fill=lift,inner sep=1.8pt}]
\begin{scope}[shift={(-4.16,0)}]
\coordinate (a) at (-1.65,-1.55);
\coordinate (b) at (.65,-1.55);
\coordinate (c) at (.65,.75);
\coordinate (d) at (-1.65,.75);
\coordinate (e) at (-.33,-.91);
\coordinate (f) at (1.97,-.91);
\coordinate (g) at (1.97,1.39);
\coordinate (h) at (-.33,1.39);
\fill[ink!5] (a)--(d)--(h)--(g)--(f)--(b)--cycle;
\draw[ink!55,dashed] (a)--(e)--(h) (e)--(f);
\shade[left color=lift!20,right color=lift!50] (g)--(a)--(b)--cycle;
\draw[lift,thick,densely dashed] (a)--(g);
\draw[lift,thick] (g)--(b)--(a);
\fill[ink,opacity=.10] (b)--(f)--(g)--(c)--cycle;
\fill[ink,opacity=.05] (d)--(c)--(g)--(h)--cycle;
\draw[ink,thick] (a)--(d)--(h)--(g)--(f)--(b);
\draw[ink,thick,preaction={draw=white,line width=2.3pt}]
 (d)--(c)--(b) (c)--(g);
\foreach \p/\i/\pos in {g/0/above,a/1/below,b/2/below}
  \node[dot,label={\pos:$v_{\i}$}] at (\p) {};
\coordinate (p) at (barycentric cs:g=4,a=4,b=2);
\fill[lift] (p) circle(2pt);
\draw[lift] (p)--++(-.75,.37) node[left] {$\phi(y)$};
\node at (0,-2.63) {$[-1,1]^3$};
\end{scope}
\begin{scope}[shift={(3.85,0)}]
\foreach \i in {0,...,5} \coordinate (w\i) at ({60+60*\i}:2);
\fill[ball!7] (0,0) circle(1.36);
\draw[ink,thick] (w0)--(w1)--(w2)--(w3)--(w4)--(w5)--cycle;
\draw[ink!75] (w0)--(w2) (w0)--(w3) (w0)--(w4);
\filldraw[fill=lift!17,draw=lift,thick] (w0)--(w3)--(w4)--cycle;
\draw[ball,thick,dashed] (0,0) circle(1.36);
\foreach \p/\i/\pos in {0/0/above,3/1/below,4/2/below}
  \node[dot,label={\pos:$w_{\i}$}] at (w\p) {};
\coordinate (y) at (barycentric cs:w0=4,w3=4,w4=2);
\fill[lift] (y) circle(2pt) node[right] {$y$};
\node[ball] at (-.61,.39) {$B$};
\node at (0,-2.73) {$G^\top[-1,1]^3$};
\end{scope}
\draw[->,ink,thick] (-1.68,.38)--(1.25,.38) node[midway,above] {$G^\top$};
\draw[->,lift,thick] (1.25,-.38)--(-1.68,-.38) node[midway,below] {$\phi$};
\end{tikzpicture}
\caption{A cube and its triangulated image for $n=3$, $m=2$.
The dashed circle bounds the covered ball $B$. For $y$ in the shaded
triangle, $\phi(y)$ has the same barycentric coordinates in the triangle
on the left. Here $w_i=G^\top v_i$ for $i=0,1,2$.}
\label{fig:lift}
\end{figure}

Note that in Lemma~\ref{rudin}, the domain and the image lie in the same Euclidean space. Thus, to apply the lemma, we need to seek a continuous map
$\phi:\Ball(0,R)\to [-1,1]^n$ satisfying $G^\top\phi(y)=y$.
The first thought leads us to the Moore--Penrose pseudoinverse. However, it turns out not to be a suitable candidate in general. The main reason is that the pseudoinverse gives the preimage of smallest Euclidean norm, and this preimage may lie outside $[-1,1]^n$. For example, for
$G^\top=(2,1)$ the point $3$ has preimage $(1,1)^\top$, while
$(G^\top)^\dagger 3=(6/5,3/5)^\top$. We use a triangulation (Figure~\ref{fig:lift}) to keep the
chosen preimages in the cube.

\begin{lemma}\label{lift}
There is a continuous piecewise affine map $\phi:G^\top [-1,1]^n \to [-1,1]^n$
such that $G^\top\phi(y)=y$ for all $y\in G^\top [-1,1]^n$.
\end{lemma}
\begin{proof}
Since $[-1,1]^n=\conv\{-1,1\}^n$, its image is the polytope
$\conv(G^\top\{-1,1\}^n)$. By \eqref{radius} it has dimension $m$.
Triangulate this polytope into $m$-simplices meeting along common faces, using only vertices of the polytope. For each vertex $w$ of the triangulation, choose once and for all a
$v(w)\in\{-1,1\}^n$ with $G^\top v(w)=w$. This is possible because the
construction uses only vertices of the image polytope. On a simplex
$[w_0,\dots,w_m]$, write $v_i=v(w_i)$ and set
\begin{equation}\label{liftformula}
y=\sum_{i=0}^m\lambda_iw_i
\quad\Longrightarrow\quad
\phi(y)=\sum_{i=0}^m\lambda_i v_i,
\qquad \lambda_i\ge0,\quad\sum_{i=0}^m\lambda_i=1.
\end{equation}
On a common face, the coefficients of all vertices outside that face
vanish. The remaining coefficients are the unique barycentric coordinates
in the face. Thus the affine maps agree on overlaps. Moreover, they define a continuous
map on the finite union of simplices since each affine map is continuous on its simplex. Convexity gives $\phi(y)\in [-1,1]^n$,
and linearity gives
\[
G^\top\phi(y)= G^\top \left( \sum_{i=0}^m \lambda_i v_i \right)
=\sum_{i=0}^m\lambda_iG^\top v_i
=\sum_{i=0}^m\lambda_iw_i=y.\qedhere
\]
\end{proof}

\subsection{Controlling the full increment}
Choose
\[
\theta=\min\left\{\tfrac12-a,\frac{c_L\kappa}{2C_1}\right\}.
\]
Restrict $\phi$ to $\Ball(0,R)$ and define
\[
F(y)=G^\top\phi(y)+\frac{\theta}{2}S(\phi(y))
=y+\frac{\theta}{2}S(\phi(y)).
\]
This map is continuous. By \eqref{quadratic} and the choice of $\theta$,
\[
\|F(y)-y\|_2\le\frac{\theta C_1}{2}\sqrt n\le R/4.
\]
Lemma~\ref{rudin} with $\eta=1/2$ gives
$F(B^m(0,R))\supseteq B^m(0,R/2)$. By \eqref{increment}, the vector
of increments at $V=\phi(y)$ is exactly $2\theta F(y)$:
$$
\begin{aligned}
(M_j(P)- M_j(U))_{j=1}^m &= ( 2\theta\langle g_j,V\rangle + \theta^2 V^\top A_j V )_{j=1}^m
= 2\theta G^\top V + \theta^2 S(V)\\
&= 2\theta \left(G^\top V+\frac{\theta}{2} S(V) \right) 
=2\theta \left(G^\top \phi(y)+\frac{\theta}{2} S(\phi(y)) \right) = 2\theta F(y). 
\end{aligned}
$$

Consider the target
$(R \cdot \sgn(M_j(U))/(4\sqrt m))_{j=1}^m$. It has $\ell_2$-norm $R/4$, so there is a $y$ with
$F(y)=(R \cdot \sgn(M_j(U))/(4\sqrt m))_{j=1}^m$. For $V=\phi(y)$ and $P=U+\theta V$, this gives
\[
M_j(P)-M_j(U)=D\cdot \sgn(M_j(U)),\qquad
D=\frac{\theta R}{2\sqrt m}=d_0\sqrt{\frac nm},
\qquad d_0=\frac{\theta c_L\kappa}{2}.
\]
Consequently,
\begin{equation}\label{bias}
\|P\|_\infty\le a+\theta\le1/2,\qquad
|M_j(P)|=|M_j(U)|+D\ge D\quad(j\in[m]).
\end{equation}

\section{Completion of the proof}\label{sec:completion}
Keep the matrices, vectors, thresholds and bias fixed. Sample $X\sim\mu_P$ and,
independently, $K\sim\Unif([n])$. Write $\xi=X-P$. The coordinates of
$\xi$ are independent, centered and bounded by $2$ in absolute value.
Since $A_j$ has zero diagonal, $\E_X\xi^\top A_j\xi=0$. By \eqref{mean},
\begin{equation}\label{eq:fluctuation}
q_j(X)-M_j(P)=\xi^\top A_j\xi+\langle 2A_jP+b_j,\xi\rangle.
\end{equation}
Here $2A_jP+b_j=2g_j+2\theta A_jV$. By the triangle inequality,
\[
\begin{aligned}
\|2A_jP+b_j\|_2
&\le 2\|A_j\|_{\op}\|P\|_2+\|b_j\|_2\\
&\le 2\frac{C_1}{\sqrt n}\cdot\frac{\sqrt n}{2}+2=C_1+2,
\end{aligned}
\]
where we use \eqref{quadratic}, \eqref{hs} and \eqref{bias}.

If the left side of \eqref{eq:fluctuation} exceeds $D$ in absolute value,
at least one term on the right exceeds $D/2$ in absolute value.
By Appendix~\ref{app:hw} and the matrix bounds on $\mathcal G$,
\begin{align*}
\Pp_X(|\xi^\top A_j\xi|>D/2)
&\le2\exp\big(-c\min\{D^2,D\sqrt n\}\big),\\
\Pp_X(|\langle2A_jP+b_j,\xi\rangle|>D/2)&\le2e^{-cD^2}.
\end{align*}
Since $d_0\le1$ and $m\ge1$, we have $D\le\sqrt n$. Thus for an
absolute constant $c_2>0$,
\begin{equation}\label{eq:fartail}
\Pp_X(|q_j(X)-M_j(P)|>D)\le4e^{-c_2D^2}.
\end{equation}

Let $\mathcal C_j$ be the event that the $j$th hypersurface slices
$\{X,X^{\oplus K}\}$. On $\mathcal C_j$ one endpoint has sign opposite
to $M_j(P)$, so its deviation from the mean strictly exceeds $D$ by
\eqref{bias}. For every vertex $x$ and coordinate $k$,
\[
\frac{\mu_P(x^{\oplus k})}{\mu_P(x)}
=\frac{1-P_kx_k}{1+P_kx_k}\le3.
\]
Summing over vertices in any set $E$ gives
$\Pp_{X \sim \mu_P}(X^{\oplus k}\in E)\le3\Pp_{X \sim \mu_P}(X\in E)$. Averaging over $K$ and
using \eqref{eq:fartail} at the two endpoints yields
\[
\begin{aligned}
\Pp_{X,K}(\mathcal C_j) &= \Pp_{X,K} \left( (X,K) \colon q_j(X)q_j(X^{\oplus K})<0 \right)\\
&= \frac{1}{n} \sum_{k=1}^n \Pp_X( X\colon q_j(X)q_j(X^{\oplus k})<0)\\
& \le \frac{1}{n} \sum_{k=1}^n \Big[ \Pp_X(|q_j(X)-M_j(P)|>D) \\ &\hspace{5em}{}+ \Pp_X(|q_j(X^{\oplus k})-M_j(P)|>D) \Big]\\
&\le 4 \cdot \Pp_X(|q_j(X)-M_j(P)|>D) \le16e^{-c_2D^2},
\end{aligned}
\]
and thus the union bound gives
\[
\Pp_{X,K}\left(\bigcup_{j=1}^m\mathcal C_j\right)
\le16m\exp(-c_2d_0^2n/m).
\]
Take $c_0=\min\{\delta,c_2d_0^2/3\}$. If $m\le c_0n/\log n$ and
$n$ is sufficiently large, the last expression is at most
$16mn^{-3}\le16n^{-2}<1$. Hence an unsliced edge exists.
The event $\mathcal G$ was fixed before the thresholds were chosen,
so the conclusion holds on that same event for every threshold vector $(t_j)_{j=1}^m$.
Proposition~\ref{prop:good} now proves Theorem~\ref{thm:main}.
\hfill$\square$

\section{Proof of the random linear models}

By running the same argument with no quadratic term, we can prove
Theorem~\ref{thm:linear Gaussian}. We let $U=0$, put $B=[b_1\ \cdots\ b_m]$,
and consider the good event for $B$ on which
\[
\|B\|_{\op}\le 3,\qquad
\inf_{\|w\|_2=1}\|Bw\|_1\ge \frac{\sqrt n}{8}.
\]
As in the proof of Proposition~\ref{prop:good}, this event has probability
at least $1-e^{-c_1n}$ for $m\le\delta n$ and all sufficiently large $n$.
Indeed, \eqref{eq:gaussop} gives
$\Pp_b(\|B\|_{\op}>3)\le e^{-n/2}$. For each fixed unit vector $w$,
$Bw\sim N(0,I_n/n)$, so
\[
\E\|Bw\|_1=\sqrt{2n/\pi},\qquad
\Pp_b\big(\|Bw\|_1<\sqrt n/4\big)\le e^{-n/64}
\]
by the same Gaussian concentration argument. Taking a union bound over
$\mathcal N_{1/40}$, we obtain $\|Bu\|_1\ge\sqrt n/4$ at every net point
except on a set of probability at most $81^m e^{-n/64}$. If also
$\|B\|_{\op}\le3$, then for every unit vector $w$, taking
$u\in\mathcal N_{1/40}$ with $\|w-u\|_2\le1/40$ gives
\[
\|Bw\|_1\ge\|Bu\|_1-\sqrt n\|B\|_{\op}\|w-u\|_2
\ge \frac{\sqrt n}{4}-\frac{3\sqrt n}{40}\ge\frac{\sqrt n}{8}.
\]

Fix $B$ on this event. By Lemma~\ref{dual},
$B^\top[-1,1]^n$ contains the closed Euclidean ball of radius $\sqrt n/8$.
In this case there is no quadratic perturbation, and we have
\[
M_j(P)=\langle b_j,P\rangle-t_j=\theta(B^\top V)_j-t_j.
\]
Now fix arbitrary thresholds $t_1,\dots,t_m$. By the covering, we can
choose $V\in[-1,1]^n$ such that
\[
(B^\top V)_j=\frac18\sqrt{\frac nm}\,\sgn(-t_j)
\qquad\text{for every }j\in[m],
\]
since the vector on the right has Euclidean norm $\sqrt n/8$. Here we
again take $\sgn(0)=1$. Taking $\theta=1/2$, we have
$\|P\|_\infty\le1/2$ and
\[
|M_j(P)|=|t_j|+\frac1{16}\sqrt{\frac nm}.
\]

Finally, let $X$ follow the distribution $\mu_P$ and let $\xi=X-P$.
Since $q_j(X)-M_j(P)=\langle b_j,\xi\rangle$ and
$\|b_j\|_2\le\|B\|_{\op}\le3$, the linear subgaussian estimate gives
\[
\Pp_X\left(|q_j(X)-M_j(P)|>\frac1{16}\sqrt{\frac nm}\right)
\le 2e^{-cn/m}.
\]
As in Section~\ref{sec:completion}, the probability for the flipped
endpoint is at most three times this bound. Taking a union bound, we obtain
\[
\Pp_{X,K}\left(\bigcup_{j=1}^m\mathcal C_j\right)
\le 8m e^{-cn/m}<1
\]
for $m\le c_0n/\log n$, provided $c_0$ is sufficiently small and $n$ is
sufficiently large. Since the good event depends only on $B$, this proves
Theorem~\ref{thm:linear Gaussian} for every choice of thresholds. \hfill\qed

\medskip

Now we use Theorem~\ref{thm:linear Gaussian} to prove
Theorem~\ref{thm:linear uniform sphere}. The key observation is that the
pushforward of $N(0,I_n/n)$ under radial projection onto the unit sphere
is the uniform distribution on the sphere, since the Gaussian distribution
we consider is rotationally invariant. Let
$\pi\colon\R^n\setminus\{0\}\to\mathbb S^{n-1}$ be the radial projection.
Consider the map
\[
\pi^m\colon (b_1,\dots,b_m)\longmapsto
\left(\frac{b_1}{\|b_1\|_2},\dots,\frac{b_m}{\|b_m\|_2}\right).
\]
On $(\R^n\setminus\{0\})^m$, we consider the product of $m$ copies of
$N(0,I_n/n)$. Its pushforward under $\pi^m$ is the product of $m$ copies
of the uniform distribution on the sphere.

Consider the exceptional set in Theorem~\ref{thm:linear uniform sphere},
\begin{equation}\label{eq:exceptional set}
\left\{(u_1,\dots,u_m)\in(\mathbb S^{n-1})^m\colon
\begin{array}{l}
\text{there exist thresholds }t_1,\dots,t_m\text{ such that}\\
\{\langle u_j,x\rangle=t_j\}_{j=1}^m\text{ slice all Boolean edges}
\end{array}\right\}.
\end{equation}
Observe that if $(u_1,\dots,u_m)$ lies in \eqref{eq:exceptional set},
then for every $a_1,\dots,a_m>0$, the $m$ hyperplanes
$\{\langle a_ju_j,x\rangle=a_jt_j\}_{j=1}^m$ slice all Boolean edges,
since
\[
\langle a_ju_j,x\rangle-a_jt_j=a_j(\langle u_j,x\rangle-t_j).
\]
Therefore, every $(a_1u_1,\dots,a_mu_m)$ in the preimage of
$(u_1,\dots,u_m)$ under $\pi^m$ lies in the exceptional set of
Theorem~\ref{thm:linear Gaussian}. The probability of
\eqref{eq:exceptional set}, by the pushforward observation, is the product Gaussian measure of its preimage,
which is at most $e^{-c_1n}$ by Theorem~\ref{thm:linear Gaussian}. \hfill\qed

\begin{remark}
From the proof of the fact that Theorem~\ref{thm:linear Gaussian} implies Theorem~\ref{thm:linear uniform sphere}, we see the power of having a statement that holds simultaneously for every choice of thresholds $(t_j)_{j=1}^m$ compared to fixing the thresholds at first.
\end{remark}

\appendix
\section{Chi-square distribution and Chernoff tails}\label{app:chi}
Let $Z_1,\dots,Z_d$ be independent standard Gaussian variables and put
\[
Q=\sum_{i=1}^dZ_i^2.
\]
Then $Q\sim\chi_d^2$ and $\E Q=d$.  We use the following
Laurent--Massart bounds \cite{LaurentMassart2000}: for every $x\geq0$,
\[
\Pp(Q-d\geq2\sqrt{dx}+2x)\leq e^{-x},
\qquad
\Pp(d-Q\geq2\sqrt{dx})\leq e^{-x}.
\]

Indeed, for a standard Gaussian variable $Z$ and $\lambda<1/2$, a direct
Gaussian integral gives
\[
\E e^{\lambda Z^2}=(1-2\lambda)^{-1/2}.
\]
Independence therefore gives the moment-generating function
\begin{equation}\label{eq:chisquaremgf}
\E e^{\lambda Q}=(1-2\lambda)^{-d/2}.
\end{equation}
We now derive the two tails separately.

\medskip
\noindent\textit{Lower tail.}
The case $x=0$ is immediate, so suppose $x>0$.  For every $\lambda>0$,
Markov's inequality gives
\begin{align*}
\Pp(d-Q\geq2\sqrt{dx})
&=\Pp\left(e^{-\lambda(Q-d)}
       \geq e^{2\lambda\sqrt{dx}}\right)\\
&\leq e^{-2\lambda\sqrt{dx}}
       \E e^{-\lambda(Q-d)}.
\end{align*}
By \eqref{eq:chisquaremgf}, applied with $-\lambda$,
\[
\log\E e^{-\lambda(Q-d)}
=d\lambda-\frac d2\log(1+2\lambda).
\]
The elementary inequality
\[
\log(1+2\lambda)\geq2\lambda-2\lambda^2
\qquad(\lambda\geq0)
\]
shows that
\[
\log\E e^{-\lambda(Q-d)}\leq d\lambda^2.
\]
Consequently,
\[
\Pp(d-Q\geq2\sqrt{dx})
\leq\exp\bigl(d\lambda^2-2\lambda\sqrt{dx}\bigr).
\]
Choosing
\[
\lambda=\sqrt{\frac{x}{d}}
\]
makes the exponent equal to
\[
d\frac{x}{d}-2\sqrt{\frac{x}{d}}\sqrt{dx}
=x-2x=-x.
\]
This proves
\[
\Pp(d-Q\geq2\sqrt{dx})\leq e^{-x}.
\]

\medskip
\noindent\textit{Upper tail.}
Again suppose $x>0$.  For $0<\lambda<1/2$, Markov's inequality and
\eqref{eq:chisquaremgf} give
\begin{align*}
\Pp(Q-d\geq2\sqrt{dx}+2x)
&\leq
\exp\bigl(-\lambda(2\sqrt{dx}+2x)\bigr)
\E e^{\lambda(Q-d)}.
\end{align*}
Moreover,
\begin{align*}
\log\E e^{\lambda(Q-d)}
&=-d\lambda-\frac d2\log(1-2\lambda)\\
&\leq\frac{d\lambda^2}{1-2\lambda}.
\end{align*}
For clarity, the last inequality follows by expanding the logarithm:
\begin{align*}
-\lambda-\frac12\log(1-2\lambda)
&=\sum_{k=2}^{\infty}\frac{2^{k-1}}{k}\lambda^k\\
&\leq\sum_{k=2}^{\infty}2^{k-2}\lambda^k
=\frac{\lambda^2}{1-2\lambda}.
\end{align*}
Set
\[
s=\sqrt{\frac{x}{d}},
\qquad
\lambda=\frac{s}{1+2s}.
\]
Then $1-2\lambda=(1+2s)^{-1}$ and
\[
2\sqrt{dx}+2x=2ds(1+s).
\]
The exponent in the preceding Chernoff bound is therefore at most
\begin{align*}
\frac{d\lambda^2}{1-2\lambda}
-\lambda(2\sqrt{dx}+2x)
&=\frac{ds^2}{1+2s}
-\frac{2ds^2(1+s)}{1+2s}\\
&=-ds^2=-x.
\end{align*}
This proves
\[
\Pp(Q-d\geq2\sqrt{dx}+2x)\leq e^{-x}.
\]

As a consequence of the two bounds and a union bound,
\begin{equation}\label{eq:chitail}
\Pp\bigl(|Q-d|\geq2\sqrt{dx}+2x\bigr)\leq2e^{-x}.
\end{equation}
In particular, if $0<t<1$ and $x=t^2d/16$, then
\[
2\sqrt{dx}+2x
=\frac{td}{2}+\frac{t^2d}{8}<td.
\]
It follows that
\[
\Pp(|Q-d|>td)
\leq2\exp\left(-\frac{t^2d}{16}\right)
\leq2e^{-ct^2d}.
\]

\section{Gaussian matrix and Wigner operator norms}\label{app:opnorm}
\subsection{Rectangular Gaussian matrices}
Let $Z$ be a $d\times m$ matrix with independent standard Gaussian entries.
For $t\geq0$, we have
\begin{equation}\label{eq:gaussop}
\Pp\bigl(\|Z\|_{\op}>\sqrt d+\sqrt m+t\bigr)\leq e^{-t^2/2}.
\end{equation}
Indeed, Gordon's Gaussian comparison inequality \cite{Gordon1985} gives
\[
\E\|Z\|_{\op}\leq\sqrt d+\sqrt m.
\]
Moreover, $Z\mapsto\|Z\|_{\op}$ is $1$-Lipschitz with respect to the
Hilbert--Schmidt norm.  Gaussian concentration \cite{BLM} proves \eqref{eq:gaussop}.

\subsection{Symmetric zero-diagonal Wigner matrices}
Let $A$ be symmetric with $A_{ii}=0$ and independent upper-triangular entries
$A_{ij}\sim N(0,n^{-2})$.  Let $B$ have independent entries
$N(0,(2n^2)^{-1})$.  Then
\[
\widetilde A:=B+B^\top-\diag(B+B^\top)
\]
has the same law as $A$, and
\[
\|\widetilde A\|_{\op}\leq2\|B\|_{\op}+2\max_i|B_{ii}|.
\]
Writing $B=(\sqrt{2}\,n)^{-1}Z$ and applying \eqref{eq:gaussop} with $t=\sqrt n$, together with
$\max_i|B_{ii}|\leq\|B\|_{\op}$, gives $4\|B\|_{\op}\le 6\sqrt{2}/\sqrt n$ except on a set of probability at most $e^{-n/2}$. Thus
\begin{equation}\label{eq:Wignerop}
\Pp\left(\|A\|_{\op}>\frac{9}{\sqrt n}\right)\leq e^{-n/2}.
\end{equation}

\section{Hanson--Wright and linear subgaussian estimates}\label{app:hw}
For a real random variable $Y$, we use the Orlicz norm
\[
\|Y\|_{\psi_2}
:=\inf\left\{s>0:
\E\exp\left(\frac{Y^2}{s^2}\right)\leq2\right\}.
\]
A random variable is called \emph{subgaussian} when this norm is finite.
This definition is equivalent, up to absolute constants, to the Gaussian-type
tail estimate
\[
\Pp(|Y|>t)\leq2\exp\left(-c\frac{t^2}{\|Y\|_{\psi_2}^2}\right).
\]
In the application above, conditional on $P$, each
$\xi_i=X_i-P_i$ is centered and satisfies $|\xi_i|\leq2$.  Hence
$\|\xi_i\|_{\psi_2}\leq C$ uniformly in $i$ and in the admissible bias $P$.

We use the following standard form of the Hanson--Wright inequality
\cite[Theorem~1.1]{RudelsonVershynin2013}.  If
$\xi=(\xi_1,\dots,\xi_d)$ has independent centered subgaussian coordinates
with $\|\xi_i\|_{\psi_2}\leq K$, then for every real $d\times d$ matrix $B$ and $t>0$,
\[
\Pp\left(\left|\xi^\top B\xi-\E\xi^\top B\xi\right|>t\right)
\leq2\exp\left[-c\min\left\{
\frac{t^2}{K^4\|B\|_{\HS}^2},
\frac{t}{K^2\|B\|_{\op}}
\right\}\right].
\]
We also use
\[
\Pp(|\langle v,\xi\rangle|>t)
\leq2\exp\left(-c\frac{t^2}{K^2\|v\|_2^2}\right).
\]

\section*{Acknowledgment of AI use}
The authors acknowledge the use of ChatGPT Astra 6.3 (OpenAI) during
the preparation of this manuscript. The main ideas of the proof,
including the strategy of choosing a common bias that keeps all
polynomial values sufficiently far from their respective thresholds,
the linear covering argument, the application of Rudin's perturbation
lemma, and the construction of a continuous right inverse, are due
to the authors. ChatGPT assisted in formulating the good event,
estimating the probability of its complement, checking calculations,
identifying relevant literature, tracing the history of the problem,
and improving the exposition. All mathematical statements, proofs,
and conclusions were independently verified by the authors, who take
full responsibility for the content of the paper.

\bigskip
\noindent\begin{minipage}{\linewidth}
\small\raggedright
\textsc{Chun-Kai Tseng}\\
Department of Mathematics, Michigan State University, East Lansing, MI 48824, USA\\
\href{mailto:tsengc10@msu.edu}{\texttt{tsengc10@msu.edu}}

\medskip
\textsc{Alexander Volberg}\\
Department of Mathematics, Michigan State University, East Lansing, MI 48824, USA\\
Max Planck Institute for Mathematics, 53111 Bonn, Germany\\
\href{mailto:volberg@math.msu.edu}{\texttt{volberg@math.msu.edu}}
\end{minipage}

\end{document}